\documentclass[12pt,a4paper,reqno]{amsart}
\usepackage{amsmath}
\usepackage{amssymb}
\usepackage{enumitem}
\usepackage{geometry}
\usepackage{mathtools,nccmath}
\usepackage{etoolbox} % Provides \ifblank and \AtBeginEnvironment.
\usepackage{xparse} % Provides \NewDocumentCommand on older LaTeX engines.
\usepackage{amsthm}
\usepackage{tikz}
\usetikzlibrary{shapes}
\usepackage{mathrsfs}
\usepackage{hyperref}
\usetikzlibrary{arrows}
\usepackage[utf8]{inputenc}
\numberwithin{equation}{section}
\usepackage{tikz-cd}
\usepackage[T1]{fontenc}
\usepackage{txfonts}

\usetikzlibrary{calc}
\usepackage{comment}
\usepackage{xcolor}

\usepackage[%
shortalphabetic, % shorter alphabetic label using only the first letter of each author name
abbrev, % = initialsa,short-journals,short-months,short-publishers,
backrefs, % disabled for cleaner TeXifier compilation
]{amsrefs}
\hypersetup{%
	linktoc=all, % make text (section), page number (page), both (all) or nothing (none) be link on TOC, LOF and LOT
	colorlinks=true,
	citecolor=magenta,
}

\renewcommand{\eprint}[1]{\href{https://arxiv.org/abs/#1}{arXiv:#1}}
\NewDocumentCommand\Crefnameitem { m m m O{\textup} O{(\roman*)}} {%
	\Crefname{#1enumi}{#2}{#3} % crefname for items in #1
	\AtBeginEnvironment{#1}{%
		\crefalias{enumi}{#1enumi}%
		\setlist[enumerate,1]{
			label={#4{#5}.},
			ref={#5}
		}%
	}
}

\usetikzlibrary{%
	cd, %tikzcd, for commutative diagram
	shapes, %additional shapes
	arrows, %additional arrows
}
\NewDocumentCommand\placeholder{}{\:\cdot\:} % modefy as needed
\NewDocumentCommand\NewPairedDelimiterS{mmm}{%
	\DeclarePairedDelimiterX{#1}[1]{#2}{#3}%
	{\ifblank{##1}{\placeholder}{##1}}%
}
\NewDocumentCommand\NewPairedDelimiterSS{mmmO{,}}{%
	\DeclarePairedDelimiterX{#1}[2]{#2}{#3}%
	{\ifblank{##1}{\placeholder}{##1}%
		#4%
		\ifblank{##2}{\placeholder}{##2}}%
}
\NewPairedDelimiterS\abs\lvert\rvert % |...|
\NewPairedDelimiterS\norm\lVert\rVert % ||...||
\NewPairedDelimiterS\lrangle\langle\rangle % <...>
\NewPairedDelimiterS\paren\lparen\rparen % (...)
\NewPairedDelimiterS\lrbrack\lbrack\rbrack % [...]
\NewPairedDelimiterS\lrbrace\lbrace\rbrace % {...}
\NewPairedDelimiterS\ceil\lceil\rceil % ceiling
\NewPairedDelimiterS\floor\lfloor\rfloor % floor
\NewPairedDelimiterS\bra\langle\vert % <...|
\NewPairedDelimiterS\ket\vert\rangle % |...>
\NewPairedDelimiterS\normord{\mathopen{:}}{\mathclose{:}} % :...:
\NewPairedDelimiterSS\braket\langle\rangle[%
\,\delimsize\vert\,\mathopen{}%
] % <..|..>
\NewPairedDelimiterSS\pairing\langle\rangle
\NewPairedDelimiterSS\inner\lparen\rparen
\NewPairedDelimiterSS\Liebracket\lbrack\rbrack
\newtheorem{thm}{Theorem}[section]
\newtheorem*{theorem*}{Theorem}

\newtheorem{prop}[thm]{Proposition}
\newtheorem{lm}[thm]{Lemma}

\newtheorem{coro}[thm]{Corollary}

\theoremstyle{definition}

\newtheorem{innercustomgeneric}{\customgenericname}
\providecommand{\customgenericname}{}
\newcommand{\newcustomtheorem}[2]{%
	\newenvironment{#1}[1]
	{%
		\renewcommand\customgenericname{#2}%
		\renewcommand\theinnercustomgeneric{##1}%
		\innercustomgeneric
	}
	{\endinnercustomgeneric}
}
\newcustomtheorem{customthm}{Theorem}
\newcustomtheorem{customcor}{Corollary}

\newcommand{\bt}{\boxtimes}

\newcommand{\ot}{\otimes}

\newcommand{\1}{{{\bf 1}}}
\newcommand{\id}{{\rm id}}
\newcommand{\Hom}{{\rm Hom}\,}

\newcommand{\End}{{\rm End}\,}

\newcommand{\Rep}{{\rm Rep}\,}

\newcommand{\FPdim}{{\rm FPdim}\,}

\newcommand{\Z}{\mathbb{Z}}

	\def\wt{{\rm wt}}

	\def\C{{\mathbb C}}

	\def\Z{{\mathbb Z}}

	\def\1{{\bf 1}}
	
	\def \End{{\rm End}}
	\def \Hom{{\rm Hom}}

	\def \g{\mathfrak{g}}

	\def \C {\mathbb{C}}
	
	\def\Id{\mathrm{Id}}

	\def\sl{\mathfrak{sl}}

	\def\<{\langle}
	\def\>{\rangle}

	\newcommand\CC{\mathcal C}

	\def\cC{\mathcal{C}}

	\def\CC{\mathcal{C}}

	\newcommand \WV {\begin{smallmatrix}W\\WV\end{smallmatrix}}

	\def\<{\langle}
	\def\>{\rangle}
	
	\newcommand{\jq}[1]{}
	
	\allowdisplaybreaks
	
	\makeatletter
	\providecommand*{\braiding@longrightarrowfill}{%
		\arrowfill@\relbar\relbar\longrightarrow}
	\providecommand*{\xlongrightarrow}[2][]{%
		\ext@arrow 0359\braiding@longrightarrowfill{#1}{#2}}
	\makeatother
	
	\hypersetup{pdftitle={Unitary realization of modular subcategories and a ribbon obstruction}}
\begin{document}
		\title[Subcategories and ribbon obstruction]{VOA realization of modular subcategories and a ribbon obstruction}
		\date{}
		\author{Binghui Li}
		\address{Department of Mathematics, Sichuan university, Chengdu, China}
		\email{2024322010028@stu.scu.edu.cn}
		
		\author{Jianqi Liu}
		\address{Department of Mathematics, New Uzbekistan University, Tashkent, Uzbekistan}
		\email{j.liu@newuu.uz}

		\begin{abstract}
			In this paper, we show that the signed semion category, which is
			a sub-MTC of $\Rep(M(3,5))$, is not ribbon equivalent to the module
			category of any strongly rational vertex operator algebra (VOA).
			This gives a counterexample to the conjecture that every modular
			tensor category (MTC) admits such a realization.
			On the other hand, we prove that every sub-MTC of the module
			category of a positive-definite even lattice VOA, an affine VOA
			at positive integral level, a parafermion VOA $K(\sl_2,k)$, or
			a unitary Virasoro minimal model is ribbon equivalent to the
			module category of a completely unitary strongly rational VOA.
		\end{abstract}
		\maketitle

		\section{Introduction}
		The module category $\Rep(V)$ of a strongly rational vertex operator
		algebra (VOA) $V$ is a modular tensor category (MTC) \cite{MS89,H08}.  Conversely,
		it is a long-standing question whether a prescribed modular tensor category can
		be realized as the module category of a VOA. This is the reconstruction conjecture in the theory of VOAs and MTCs. 
		For unitary MTCs, this was stated in \cite{Ho03,EG22}, which is essentially the following statement: 
		\[
		\begin{gathered}
			\text{Every unitary MTC is ribbon equivalent to }\Rep(V)\\
			\text{for some strongly rational VOA }V
			\text{ whose irreducible modules are unitarizable.}
		\end{gathered}
		\]
		More generally, there is a boarder form that does not require unitarity \cite{CG17}: 
		\begin{equation}\label{eq:1.1}
			\begin{gathered}
				\text{Every MTC is ribbon equivalent to }\Rep(V)\\
				\text{for some strongly rational VOA }V.
			\end{gathered}
		\end{equation}
		By studying the full nondegenerate fusion subcategories of an MTC obtained from VOAs, we show in this paper that statement \eqref{eq:1.1} is {\bf false} if we insist that $V$ is strongly rational. In fact, there are examples of MTCs given by subcategories of $\Rep(V)$ for irrational VOAs $V$.
		For instance, the category $\mathcal O_{\ell,\mathrm{Ord}}$ of ordinary modules in the category $\mathcal O_\ell$ over admissible level affine VOAs $L_\ell(\g)$ is an MTC for some $\g$ and some choices of $\ell$ \cite{A16,CHY18,C19}.

		We first investigate sub-MTCs of a unitary $\Rep(V)$, where the unitary structure is compatible with the canonical VOA braiding and twist $e^{2\pi iL(0)}$. In this case, every sub-MTC of $\Rep(V)$ inherits a unitary ribbon structure. The realization equivalences constructed below preserve both the braiding and the twist. Unitarity of the module category should be distinguished from unitarity of the VOA itself \cite{DL14}. In our constructions, we use completely unitary VOAs, whose irreducible modules are unitary and whose canonical Hermitian forms on intertwining-operator spaces are positive definite \cite{Gui22,CGGH23}.
		A \emph{sub-MTC} is a full fusion subcategory whose inherited braiding is nondegenerate. We first prove the following realization theorem (see Theorems~\ref{thm:lattice}, \ref{thm:affine}, \ref{thm:parafermion}, and \ref{thm:vir-unitary}).
		
		\begin{customthm}{A}\label{thm:applications}
			Every sub-MTC of $\Rep(V)$ is ribbon equivalent to $\Rep(U)$ for some
			completely unitary strongly rational VOA $U$ in each of the following cases:
			\begin{enumerate}[label=\textup{(\arabic*)},leftmargin=2em]
				\item $V=V_L$, where $L$ is a positive-definite even lattice;
				\item $V=L_k(\g)$, where $\g$ is a finite-dimensional simple complex
				Lie algebra and $k\in\Z_{>0}$;
				\item $V=K(\sl_2,k)$, where $k\geq2$;
				\item $V=M(m,m+1)$, where $m\geq2$.
			\end{enumerate}
			In particular, we can choose the VOA $U$ mentioned above to be positive.
		\end{customthm}
		
		Here $M(p,q)=L(c_{p,q},0)$, where $c_{p,q}=1-6(p-q)^2/(pq)$.
		The fourth family of VOAs in Theorem \ref{thm:applications} consists of all unitary strongly rational
		Virasoro VOAs \cite[Section~4.1]{DL14}.
		It follows from \cite[Theorem~6.1]{ALY19} that $K(\sl_2,k)\cong W_k(k+1,k+2)$. So the third family of VOAs also includes these unitary principal $W$-algebras.
		
		Our proof of Theorem \ref{thm:applications} uses the centralizer $C_{\Rep(V)}(\mathcal{D})$ of a sub-MTC $\mathcal D$ of $\Rep(V)$.
		Using a realization of $C_{\Rep(V)}(\mathcal{D})^{\rm rev}$, a strict
		conformal-weight inequality and a
		diagonal extension, we get a realization of $\mathcal D$. The categorical cancellation was used previously in \cite[Theorem~7.6]{FFRS06} and was applied in VOA reconstruction in
		\cite[Theorem~2.3]{GRi24}. We apply the VOA extension and gluing results
		\cite{HKL15,CKM22,CKM24}; see also the holomorphic gluing principle
		\cite[Proposition~3.8]{MR24}. Complete unitarity of the resulting extensions
		follows from \cite[Theorem~4.7]{CGGH23}. The constructions in Theorem~A
		use pointed centralizers, apart from two exceptional affine factors and
		the general unitary Virasoro factors, which are handled separately.
		
		Without the unitary condition on $\Rep(V)$, the subcategory realization problem has
		a negative answer. Our second main theorem gives an obstruction to realization (see Theorem~\ref{thm:obstruction}).
		A similar result on the conformal weights of simple currents can be found in \cite[Theorem~3]{DSW26}, where the authors prove Proposition~\ref{thm:current} for nontrivial simple currents of arbitrary order.
		
		\begin{customthm}{B}\label{thm:obstruction-intro}
			Let $\mathcal C$ be a MTC whose underlying fusion category is pseudo-unitary. If $\mathcal C$ is ribbon equivalent to $\Rep(U)$ for some strongly rational VOA $U$, then we have 
			\[
			d_X=\FPdim(X)
			\]
			for any simple object $X$ in $\mathcal C$. 
			Equivalently, the spherical structure on $\mathcal C$ is the canonical. Moreover, every irreducible $U$-module has nonnegative conformal weight.
		\end{customthm}
		With 
		The following counterexample makes the failure of ribbon reconstruction
		explicit, even for a rank-two MTC contained in a VOA module category.
		
		\begin{customcor}{C}\label{thm:counterexample}
			Let $\mathcal S$ be the full subcategory of $\Rep(M(3,5))$ of the Virasoro VOA $M(3,5)$ with simple
			objects $\1$ and $J=X_{2,1}$. Then $\mathcal S$ is a modular tensor
			category, with
			\[
			J\bt_{M(3,5)}J\cong\1,\qquad d_J=-1,\qquad\theta_J=-i.
			\]
			In particular, there is no strongly rational VOA $U$ such that
			$\mathcal S\simeq\Rep(U)$ as ribbon categories.
		\end{customcor}
		
		Consequently, the statement \eqref{eq:1.1} that every MTC is ribbon equivalent to the module category of a strongly rational VOA is false.
		Note that Corollary~\ref{thm:counterexample} only claims that $\mathcal S$ is not ribbon equivalent to the module category of any strongly rational VOA. If we weaken statement \eqref{eq:1.1} to braided equivalence, then this is not a counterexample because $\mathcal S$ is clearly braided equivalent to the module category $\Rep(V_{A_1})$ of the lattice VOA $V_{A_1}$. On the other hand, if we insist on ribbon equivalence in statement \eqref{eq:1.1}, then the strong rationality assumption should be weakened, and the category $\Rep(V)$ should be replaced by a proper subcategory that has an MTC structure. In fact, one can show that $\mathcal S$ is ribbon equivalent to $\mathcal O_{-3/2,\mathrm{Ord}}(\mathfrak{so}_7)$ \cite{P07,CHY18,CKL20}.
		
		To prove Theorem~B, we first show that every nontrivial order-two simple current of a strongly rational VOA has strictly positive conformal weight. We first consider the case $c_{J,J}=-\id$. We frist use the mode identities in the simple-current extensions to exclude negative conformal weight. For conformal weight zero, we obtain a nonzero vacuum-like vector in $J$, which forces $J\cong V$. Then Theorem~B follows from applying Gannon's character argument \cite{G03}, together with Huang's comparison of the analytic and categorical $S$-matrices \cite{Z96,H08,DLN15}.
		
		These results suggest the following question. Assume $V$ is strongly rational
		and $\Rep(V)$ is unitary with its canonical ribbon structure. Is every
		sub-MTC of $\Rep(V)$ ribbon equivalent to the module category of a strongly rational VOA? A stronger statement is the realization conjecture for unitary MTCs stated at the beginning of the paper.
		Theorem~A answers the first question for the stated families, but
		does not settle the general case or the stronger realization conjecture.
		
		\subsection*{AI Declaration} We used ChatGPT (GPT 6.1) to help us search the literature, explore proof strategies, and draft and revise the manuscript. All the content in this paper was checked and written manually by the authors themselves. The authors  take responsibility for the contents of the paper.
		%\subsection{Conventions}
		
		%-------------------------------------------------------------------------------
		
		%\newpage
		
		\section{Basics on VOAs and tensor categories}
		
		In this section, we recall the basic notions and results from the theory of vertex operator algebras and tensor categories that will be used throughout the paper. We review modules and finiteness conditions for vertex operator algebras, as well as the relevant notions from fusion and modular tensor categories. Our conventions follow \cite{B86,DL93,FLM88,LL04,EGNO15,ENO05,KO02}.
		
		Let $(V,Y,\mathbf{1},\omega)$ be a vertex operator algebra (VOA) . We first recall the notions of weak, admissible, and ordinary $V$-modules. A weak $V$-module is a tuple $(M,Y_M)$, where $M$ is a vector space over $\mathbb{C}$ equipped with a linear map
		\[
		Y_M\colon V\longrightarrow \operatorname{End}(M)[[z,z^{-1}]],\qquad
		v\longmapsto Y_M(v,z)=\sum_{n\in\mathbb{Z}}v_nz^{-n-1},
		\]
		where $v_n\in\operatorname{End}(M)$ for all $n\in\mathbb{Z}$. These data satisfy the following conditions:
		\begin{enumerate}[label=(\arabic*)]
			\item The truncation condition: for any $v\in V$ and $w\in M$, one has $v_nw=0$ for $n\gg 0$.
			
			\item The vacuum property: $Y_M(\mathbf{1},z)=\Id_M$.
			
			\item The Jacobi identity: for any $u,v\in V$,
			\begin{align*}
				&z_0^{-1}\delta\left(\frac{z_1-z_2}{z_0}\right)Y_M(u,z_1)Y_M(v,z_2)
				-z_0^{-1}\delta\left(\frac{z_2-z_1}{-z_0}\right)Y_M(v,z_2)Y_M(u,z_1)\\
				&\hspace{3cm}
				=z_2^{-1}\delta\left(\frac{z_1-z_0}{z_2}\right)
				Y_M\bigl(Y(u,z_0)v,z_2\bigr).
			\end{align*}
		\end{enumerate}
		
		An admissible $V$-module is a weak $V$-module $M=\bigoplus_{n=0}^{\infty}M(n)$ satisfying
		\[
		u_mM(n)\subset M(\wt u-m-1+n)
		\]
		for homogeneous $u\in V$ and $m,n\in\mathbb{Z}$. An (ordinary) $V$-module is a weak $V$-module $M=\bigoplus_{\lambda\in\mathbb{C}}M_\lambda$ such that, for every $\lambda\in\mathbb{C}$,
		\[
		M_\lambda=\{w\in M\mid L(0)w=\lambda w\},\qquad
		\dim M_\lambda<\infty,\qquad
		M_{\lambda+n}=0\quad\text{for }n\ll 0,\ n\in\mathbb{Z}.
		\]
		It is straightforward to verify that every ordinary module is admissible.
		
		Let $M=\bigoplus_{n=0}^{\infty}M(n)$ be an admissible $V$-module. The contragredient module of $M$ is defined by $M'=\bigoplus_{n=0}^{\infty}M(n)^{\ast}$, where $M(n)^{\ast}=\Hom_{\mathbb{C}}(M(n),\mathbb{C})$. For $v\in V$, the vertex operator $Y_{M'}(v,z)$ is defined by
		\[
		\bigl\langle Y_{M'}(v,z)f,w\bigr\rangle
		=
		\left\langle f,
		Y_M\left(e^{zL(1)}(-z^{-2})^{L(0)}v,z^{-1}\right)w
		\right\rangle,
		\]
		where $\langle f,w\rangle=f(w)$ is the natural pairing $M'\times M\to\mathbb{C}$. It follows from \cite{FHL93, X00} that $(M',Y_{M'})$ is an admissible $V$-module. Moreover, if $M$ is an ordinary $V$-module, then $M$ is irreducible if and only if $M'$ is irreducible. A VOA $V$ is said to be self-dual if $V'$ is isomorphic to $V$ as a $V$-module.
		
		A VOA $V$ is said to be rational if every admissible $V$-module is a direct sum of simple admissible $V$-modules. A rational VOA $V$ is called holomorphic if it has a unique simple module, namely, the adjoint module $V$. A VOA $V$ is $C_2$-cofinite \cite{Z96} if $V/C_2(V)$ is finite-dimensional, where
		\[
		C_2(V)=\langle v_{-2}u\mid v,u\in V\rangle.
		\]
		A VOA $V$ is said to be regular if every weak $V$-module is a direct sum of simple ordinary $V$-modules \cite{DLM97}.
		
		A VOA $V=\bigoplus_{n\in\mathbb{Z}}V_n$ is said to be of CFT type if $V_n=0$ for every $n<0$ and $V_0=\mathbb{C}\mathbf{1}$. It follows from \cite{ABD04,Li99} that if $V$ is of CFT type, then $V$ is regular if and only if $V$ is rational and $C_2$-cofinite. The following well-known results concerning rational VOAs are proved in \cite{DLM98,DLM00}.
		
		% \begin{thm}
			If a VOA $V$ is rational, then the following statements hold:
			\begin{enumerate}[label=(\arabic*)]
				\item Every irreducible admissible $V$-module $M$ is an ordinary $V$-module. Moreover, there exists $\lambda\in\mathbb{C}$ such that
				\[
				M=\bigoplus_{n=0}^{\infty}M_{\lambda+n},
				\qquad M_\lambda\ne 0.
				\]
				The number $\lambda$ is called the conformal weight of $M$, denoted by $h_M$.
				
				\item There are only finitely many irreducible admissible $V$-modules up to isomorphism.
				
				\item If $V$ is also $C_2$-cofinite, then the central charge $c$ of $V$ and the conformal weight $\lambda$ of any irreducible $V$-module $M$ are rational numbers.
			\end{enumerate}
			
			A VOA is called \emph{strongly rational} if it is simple,
			rational, $C_2$-cofinite, self-dual, and of CFT type. A strongly rational VOA $V$ is said to be \emph{positive} if every irreducible
			$V$-module has a strictly positive conformal weight except $V$ itself. A strongly rational VOA $V$ is said to be \emph{completely unitary} if the following conditions are satisfied:
			\begin{enumerate}[label=(\arabic*)]
				\item $V$ is unitary \cite{DL14}.
				
				\item Any $V$-module is unitarizable.
				%Any $V$-module admits a unitary structure. Since $V$-modules are completely reducible, it suffices to assume the unitarizability of irreducible $V$-modules.
				
				\item For any irreducible unitary $V$-modules $W_i, W_j, W_k$, the nondegenerate invariant sesquilinear form introduced in \cite{Gui19} and defined on the dual vector space of type $\binom{k}{i\ j}$ intertwining operators of $V$ is positive.
			\end{enumerate}
			
			Next, we briefly review fusion categories and modular tensor categories, following \cite{EGNO15,ENO05,KO02}.
			
			A fusion category $\mathcal{C}$ is a $\mathbb{C}$-linear, abelian, semisimple,
			rigid monoidal category with finite-dimensional morphism spaces, finitely
			many isomorphism classes of simple objects and a simple unit. Its monoidal structure consists
			of a tensor product functor
			$\boxtimes\colon\mathcal{C}\times\mathcal{C}\to\mathcal{C}$ and a unit object
			$\mathbf{1}_{\mathcal{C}}$, together with associativity and unit constraints
			satisfying the standard axioms. We use $X^*$ to denote the left dual of an
			object $X\in\mathcal{C}$, and $\mathcal{O}(\mathcal{C})$ to denote the set of
			isomorphism classes of simple objects of $\mathcal{C}$. Throughout this paper,
			all subcategories of $\mathcal{C}$ are assumed to be full. By a fusion
			subcategory of $\mathcal{C}$, we mean a full tensor subcategory that is itself
			a fusion category.
			
			A very useful concept is the so called Frobenius-Perron dimension.
			Let $K_0(\mathcal{C})$ be the Grothendieck ring of a fusion category
			$\mathcal{C}$. Then there is a unique ring homomorphism
			$\operatorname{FPdim}:K_0(\mathcal{C})\to\mathbb{R}$ satisfying
			$\operatorname{FPdim}(M)\geq 1$ for any nonzero object $M$. The
			Frobenius-Perron dimension of $\mathcal{C}$ is defined to be
			$\operatorname{FPdim}(\mathcal{C})=\sum_{M\in\mathcal{O}(\mathcal{C})}
			\operatorname{FPdim}(M)^2$. 
			%In the case $\mathcal{C}$ is a fusion
			%subcategory of the module category of a rational, $C_2$-cofinite vertex operator algebra $V$, the
			%Frobenius-Perron dimension $\operatorname{FPdim}(M)$ is exactly the quantum
			%dimension $\operatorname{qdim}_{V}(M)$.
			
			A fusion category $\cC$ is called pointed if $\FPdim(X)=1$ for any simple object $X$. That is, every simple object of $\cC$ is invertible. The pointed subcategory of a fusion category $\cC$ is the fusion subcategory generated by the invertible objects of $\cC$, denoted by $\CC_{\rm pt}$.
			The adjoint subcategory of a fusion category $\cC$ is the fusion subcategory generated by $X\boxtimes X^*$ for all simple objects $X$, denoted by $\CC_{\rm ad}$. A fusion category $\cC$ is called pseudo-unitary if its
			categorical and Frobenius-Perron dimensions are equal, i.e., $\dim(C) = \FPdim(C)$.
			
			A braided fusion category is a fusion category $\mathcal{C}$ equipped with a
			natural family of isomorphisms
			$c_{X,Y}\colon X\boxtimes Y\to Y\boxtimes X$, called a braiding, satisfying
			the hexagon axioms. Let $\operatorname{Vec}$ denote the category of
			finite-dimensional complex vector spaces with the usual tensor product and
			braiding. Then $\operatorname{Vec}$ is a braided fusion category. Associated
			with a braided fusion category $\mathcal{C}$ is its reverse category
			$\mathcal{C}^{\rm rev}$, which has the same underlying fusion category as
			$\mathcal{C}$ and braiding $c^{\rm rev}_{X,Y}=c_{Y,X}^{-1}$. A braided fusion
			category $\mathcal{C}$ is called symmetric if the double braiding
			$c_{Y,X}\circ c_{X,Y}=\operatorname{id}_{X\boxtimes Y}$ for all
			$X,Y\in\mathcal{C}$. For example, the category of finite-dimensional
			representations of a finite group $G$, denoted by $\operatorname{Rep}(G)$, is a symmetric fusion category.
			
			For any collection $\mathcal{D}$ of objects in $\mathcal{C}$, its M\"uger
			centralizer $C_{\mathcal{C}}(\mathcal{D})$ is the full subcategory of
			$\mathcal{C}$ consisting of objects $Y$ such that
			$c_{Y,X}\circ c_{X,Y}=\operatorname{id}_{X\boxtimes Y}$ for every
			$X\in\mathcal{D}$. The subcategory $C_{\mathcal{C}}(\mathcal{D})$ is closed
			under the tensor product of $\mathcal{C}$ and is therefore a braided fusion
			subcategory of $\mathcal{C}$. The symmetric fusion category
			$C_{\mathcal{C}}(\mathcal{C})$ is called the M\"uger center of $\mathcal{C}$
			and is denoted by $\mathcal{C}'$. 
			
			A braided fusion category $\mathcal{C}$ is called nondegenerate if
			$\mathcal{C}'$ is braided equivalent to $\operatorname{Vec}$. A nondegenerate
			spherical braided fusion category is called a modular tensor category (MTC) . This
			definition is equivalent to the nonsingularity of the corresponding
			$S$-matrix \cite{Mu03a}. 
			If $\mathcal{C}$ is a MTC, then its reverse category $\mathcal{C}^{\rm rev}$ is also a MTC with twist $\theta_X^{-1}$ for any object $X$.
			A \emph{sub-MTC} is a full fusion subcategory whose inherited braiding
			is nondegenerate. For a sub-MTC $\mathcal D$ of a MTC $\CC$, it follows from \cite{Mu03b} that there is a ribbon equivalence
			\[
			\CC\simeq\mathcal D\bt C_{\mathcal{C}}(\mathcal{D}),
			\]
			where $\bt$ is the Deligne product. Here $C_{\mathcal{C}}(\mathcal{D})$ is also a MTC.
			
			%The Drinfeld center $\mathcal{Z}(\mathcal{C})$ of a fusion category
			%$\mathcal{C}$ is the braided fusion category whose objects are pairs
			%$(X,z_{X,-})$, where $X\in\mathcal{C}$ and
			%$z_{X,-}\colon X\boxtimes(-)\to(-)\boxtimes X$ is a natural isomorphism,
			%called a half-braiding, satisfying the standard compatibility conditions.
			
			% An object $A$ in a braided fusion category $\mathcal{C}$ is called a regular
			% commutative algebra if there are morphisms
			% $\mu\colon A\boxtimes A\to A$ and
			% $\eta\colon\mathbf{1}_{\mathcal{C}}\to A$ satisfying
			
			A regular commutative algebra in a braided fusion category $\mathcal{C}$ is a triple $(A, \mu, \eta)$ where $A$ is an object of $\mathcal{C}$, $\mu\colon A\boxtimes A\to A$ and $\eta\colon\mathbf{1}_{\mathcal{C}}\to A$ are morphisms in $\cC$ satisfying
			\begin{align*}
				\mu\circ(\mu\boxtimes\operatorname{id}_A)\circ\alpha_{A,A,A}
				&=\mu\circ(\operatorname{id}_A\boxtimes\mu),\\
				\mu\circ(\eta\boxtimes\operatorname{id}_A)\circ l_A^{-1}
				&=\operatorname{id}_A
				=\mu\circ(\operatorname{id}_A\boxtimes\eta)\circ r_A^{-1},\\
				\mu&=\mu\circ c_{A,A},
				\qquad
				\dim\operatorname{Hom}(\mathbf{1}_{\mathcal{C}},A)=1.
			\end{align*}
			Here
			$\alpha_{A,A,A}\colon A\boxtimes(A\boxtimes A)\to
			(A\boxtimes A)\boxtimes A$ is the associativity isomorphism,
			$l_A\colon\mathbf{1}_{\mathcal{C}}\boxtimes A\to A$ and
			$r_A\colon A\boxtimes\mathbf{1}_{\mathcal{C}}\to A$ are the left and right
			unit isomorphisms, respectively, and
			$c_{A,A}\colon A\boxtimes A\to A\boxtimes A$ is the braiding isomorphism.
			
			A left $A$-module $N$ is an object of $\mathcal{C}$ equipped with a morphism
			$\mu_N\colon A\boxtimes N\to N$ satisfying
			\[
			\mu_N\circ(\mu\boxtimes\operatorname{id}_N)\circ\alpha_{A,A,N}
			=
			\mu_N\circ(\operatorname{id}_A\boxtimes\mu_N), \quad \mu_N\circ(\eta\bt\operatorname{id}_N) = l_N.
			\]
			We denote the category of left $A$-modules by $\mathcal{C}_A$. For
			$N_1,N_2\in\mathcal{C}_A$, define
			$N_1\boxtimes_A N_2=(N_1\boxtimes N_2)/\operatorname{Im}(\mu_1-\mu_2)$,
			where
			\[
			\mu_1=\mu_{N_1}\boxtimes\operatorname{id}_{N_2},
			\qquad
			\mu_2=(\operatorname{id}_{N_1}\boxtimes\mu_{N_2})
			\circ(c_{A,N_1}\boxtimes\operatorname{id}_{N_2}).
			\]
			A regular commutative algebra $A$ is said to be separable if $\mu$ splits as an $A$-bimodule morphism. An algebra $A$ in a ribbon tensor category $\cC$ is said to be condensable if $A$ is a regular, commutative, and separable algebra in $\cC$ with $d_A\ne 0$ and $\theta_A=\id_A$, where $d_A$ is the categorical dimension of $A$. If $A$ is a condensable algebra in $\cC$, then $\mathcal{C}_A$ is a fusion category with tensor product
			$\boxtimes_A$. An $A$-module $N$ is called local if
			$\mu_N\circ c_{N,A}\circ c_{A,N}=\mu_N$. We denote the category of local
			$A$-modules by $\mathcal{C}_A^{\mathrm{loc}}$. Then $\mathcal{C}_A^{\mathrm{loc}}$ is a braided fusion
			category. Moreover, if $\mathcal{C}$ is a MTC, then so is
			$\mathcal{C}_A^{\mathrm{loc}}$. 
			
			The module category $\Rep(V)$ of a strongly rational VOA $V$ is a MTC with tensor product $\bt_V$ and twist $\theta_M=e^{2\pi iL(0)}$ for any $V$-module $M$ \cite{H08}. If $V$ is a completely unitary strongly rational VOA, then the unitary $V$-modules form a unitary MTC \cite{Gui19}.
			Throughout this paper, we say a MTC $\mathcal{C}$ has a \emph{realization} if there exists a strongly rational VOA $V$ such that $\mathcal{C}$ and $\Rep(V)$ are ribbon equivalent.

			%------------------------------------------------------------------------------
			
			%\newpage

			\section{Sub-MTCs and centralizers}\label{sec:criterion}
			
			This section studies the compatibility of the realization of the sub-MTCs of the module categories of strongly rational VOAs and their M\"uger
			centralizers.
			
			Recall that a VOA $U$ is called an extension of a VOA $V$ if $V$ is a conformal subalgebra of $U$.
			
			\begin{prop}\label{thm:main}
				Let $V$ and $R$ be strongly rational VOAs, let $\mathcal D\subseteq\Rep(V)$
				be a sub-MTC, and denote $\mathcal E=C_{\Rep(V)}(\mathcal{D})$. Suppose
				$F:\mathcal E^{\rm rev}\longrightarrow\Rep(R)$ is a ribbon equivalence.
				Assume that for any simple object $X$ in $\mathcal E$ except $V$, we have
				\begin{equation}\label{eq:weight-condition}
					h_X+h_{F(X^*)}>0,
				\end{equation}
				then
				\begin{equation}\label{eq:main-extension}
					U=\bigoplus_{X\in\operatorname{Irr}(\mathcal E)}X\ot F(X^*)
				\end{equation}
				is an extension of $V\ot R$ and is a strongly rational VOA, with
				$\Rep(U)\simeq\mathcal D$ as ribbon categories.
				%For this module and conformal vector, \eqref{eq:weight-condition} is also necessary for CFT type. 
				If $V,R$ are positive, then condition \eqref{eq:weight-condition} is automatic and $U$ is positive. If $V,R$ are completely unitary, then $U$ is completely unitary.
			\end{prop}
			
			\begin{proof}
				The tensor products of strongly rational VOAs are also strongly rational, with
				module categories given by the corresponding Deligne products
				\cite[Theorem~5.5]{CKM22}.
				%Their conformal weights add and their twists multiply. 
				Under the centralizer decomposition and the ribbon equivalence $F$, we have
				\[
				\Rep(V\ot R)\simeq \Rep(V)\boxtimes \Rep(R)\simeq\mathcal D\bt\mathcal E\bt\mathcal E^{\rm rev}.
				\]

				In $\mathcal E\bt\mathcal E^{\rm rev}$, define the canonical diagonal
				algebra
				\[
				A_{\mathcal E}=\bigoplus_{X\in\operatorname{Irr}(\mathcal E)}X\bt X^*.
				\]
				It is a condensable algebra, has trivial twist and nonzero categorical
				dimension $\dim(\mathcal E)$, and its local-module category is trivial
				\cite[Corollary~3.32]{DMNO13}. We transport it to
				$\Rep(V\ot R)$. Its underlying module is 
				\begin{equation}
					U=\bigoplus_{X\in\operatorname{Irr}(\mathcal E)}X\ot F(X^*),
				\end{equation}
				and $U$ is a condensable algebra in $\Rep(V\ot R)$.
				Since $F$ preserves twists, each summand has integral conformal weight.
				By condition \eqref{eq:weight-condition}, $U_n=0$ for $n<0$ and
				$U_0=\C\1$. 
				%Conversely, a negative branch gives a negative-weight vector, and a nonvacuum branch of weight zero gives $\dim U_0>1$.
				
				It follows from \cite[Theorem~3.2 and Remark~3.3]{HKL15} that $U$ is an extension of $V\ot R$. Since
				\[
				\End_U(U)\cong\Hom_{\Rep(V\ot R)}(V\ot R,U)\cong\C,
				\]
				$U$ is a simple VOA. The extension has a nonzero categorical dimension, so
				\cite[Theorem~1.2(1)]{McR22} implies that $U$ is strongly rational.
				By \cite[Theorem~3.65]{CKM24},
				\[
				\Rep(U)\simeq \Rep(V\ot R)_U^{\mathrm{loc}}\simeq (\mathcal D\bt\mathcal E\bt\mathcal E^{\mathrm{rev}})_{A_{\mathcal E}}^{\mathrm{loc}}\simeq\mathcal D\bt
				(\mathcal E\bt\mathcal E^{\rm rev})_{A_{\mathcal E}}^{\rm loc}
				\simeq\mathcal D.
				\]
				The module corresponding to $Y\in\mathcal D$ is induced from
				$Y\bt\1$ and restricts to
				$\bigoplus_X(X\bt_VY)\ot F(X^*)$.
				Balancing shows that each restriction summand has twist
				$\theta_X\theta_Y\theta_X^{-1}=\theta_Y$. Thus, the equivalence is ribbon.
				
				If $V,R$ are positive, condition \eqref{eq:weight-condition} is automatic. Since $U$ is a simple extension of $V\ot R$ of CFT-type, by \cite{HKL15}, $U$ is positive.
				Finally, if $V,R$ are completely unitary, so is $V\ot R$
				\cite[Proposition~3.31]{Gui22}. By \cite[Theorem~4.7]{CGGH23}, the simple CFT-type extension $U$ is also completely unitary.
			\end{proof}
			
			%The last assertion uses complete unitarity of the input VOAs. It does
			%not follow merely from the abstract unitarity of their ribbon categories.

			\begin{lm}\label{lem:unitary-positive}
				Every completely unitary strongly rational VOA $V$ is positive.
			\end{lm}
			\begin{proof}
				Let $M$ be an irreducible unitary $V$-module and $0\ne a\in M_h$ be a bottom
				vector. As $M$ is unitary, 
				\[(L(-1)a,L(-1)a)_M=(a,L(1)L(-1)a)_M=(a,[L(1),L(-1)]a)_M=2h(a,a)_M.\]
				Thus, $h\geq0$.
				If $h=0$, then $L(-1)a=0$. By \cite[Proposition~4.1.1]{Li96}, there exists a nonzero $V$-module homomorphism
				$f:~V\to M$, $v\mapsto v_{-1}a$, so $M\cong V$ as $V$-modules. So $V$ is positive.
			\end{proof}
			
			%\subsection{Pointed centralizers}
			Lattice VOAs associated to positive definite even lattices are completely
			unitary \cite[Table~1 and Corollary~4.11]{CGGH23}. A pointed MTC with positive categorical dimensions and
			its reverse category have completely unitary lattice-VOA realizations
			\cite[Proposition~8.2]{DNR25}.
			%is determined by its metric group $(G,q)$ \cite{JS93,DGNO10}. Every metric group is the discriminant form of a positive-definite even lattice \cite[Theorem~1.10.1 and Corollary~1.10.2]{Ni80}. 

			\begin{coro}\label{cor:pointed}
				Let $V$ be completely unitary strongly rational and let
				$\mathcal D\subseteq\Rep(V)$ be a sub-MTC. If $\mathcal D$ is pointed,
				or if $C_{\Rep(V)}(\mathcal{D})$ is pointed, then $\mathcal D$ has a completely
				unitary strongly rational realization.
			\end{coro}
			\begin{proof}
				By Lemma~\ref{lem:unitary-positive}, $V$ is positive. It follows from \cite[Proposition 3.11]{DLN15} and \cite[Lemma 4.2]{DJX13} that $\Rep(V)$ is pseudo-unitary and the categorical dimensions of irreducible $V$-modules are positive. A pointed sub-MTC of $\Rep(V)$ has a completely unitary lattice-VOA realization. For a sub-MTC $\mathcal D$ with a pointed centralizer, we can choose a lattice VOA
				realizing the reverse of its centralizer. By Proposition~\ref{thm:main},  $\mathcal D$ has a completely
				unitary strongly rational realization.
			\end{proof}
			
			%In the setting of Corollary~\ref{cor:pointed}, put $\CC=\Rep(V)$.
			We will also use the following consequence. 
			
			\begin{coro}\label{cor:pointed-ad}
				Let $V$ be completely unitary strongly rational. If every nonpointed sub-MTC of $\Rep(V)$ contains $\Rep(V)_{\rm ad}$, then every sub-MTC of $\Rep(V)$ has a completely
				unitary strongly rational realization.
			\end{coro}
			\begin{proof}
				Let $\mathcal D$ be a nonpointed sub-MTC of $\Rep(V)$. By \cite[Corollary~3.27]{DGNO10},
				\begin{equation}\label{eq:adjoint-centralizer}
					C_{\Rep(V)}(\mathcal{D})\subseteq C_{\Rep(V)}(\Rep(V)_{\rm ad})=\Rep(V)_{\rm pt}.
				\end{equation}
				That is, $\mathcal D$ has a pointed centralizer.
				Therefore, by Corollary~\ref{cor:pointed}, every sub-MTC of $\Rep(V)$ has a completely
				unitary strongly rational realization.
			\end{proof}
			
			%This condition is used for the parafermion family; the exceptional affine cases are treated separately.

			\section{Sub-MTCs for lattice, affine, and parafermion VOAs}\label{sec:classes}
			
			%We first prove parts \textup{(1)--(3)} of Theorem~\ref{thm:applications}.
			In this section, we apply the general results established in the preceding section to several important families of strongly rational vertex operator algebras.
			All VOAs considered in this section are completely unitary and strongly
			rational \cite[Table~1 and Corollary~4.11]{CGGH23}. In particular, they
			are positive by Lemma~\ref{lem:unitary-positive}.
			
			The following result is a direct consequence of \cite[Proposition~8.2]{DNR25}.
			
			\begin{thm}\label{thm:lattice}
				Let $L$ be a positive-definite even lattice, $V_L$ be the corresponding lattice VOA. Then every sub-MTC of $\Rep(V_L)$ has a completely unitary lattice-VOA realization. 
			\end{thm}
			%This proves Theorem~\ref{thm:applications}\textup{(1)}.
			%with metric group
			%\[
			% (L^*/L,q_L),\qquad q_L(\lambda+L)=e^{\pi i(\lambda,\lambda)}.
			%\]
			%A full fusion subcategory is specified by a subgroup $H\subseteq L^*/L$,
			%and it is nondegenerate exactly when $q_L|_H$ is nondegenerate.
			%Choose a positive-definite even lattice $K$ with discriminant form
			%$(H,q_L|_H)$, using \cite[Corollary~1.10.2]{Ni80}.
			%Then $\Rep(V_K)$ is ribbon equivalent to the given sub-MTC, and $V_K$
			%is completely unitary and strongly rational. 

			%\subsection{Positive-integral level affine VOAs}\label{sec:affine}
			
			Now we are ready to show that the sub-MTCs of the module categories of affine VOAs are realizable.
			
			\begin{thm}\label{thm:affine}
				Let $\g$ be a finite-dimensional simple Lie algebra, $k$ be a positive integer, $L_k(\g)$ be the corresponding simple affine VOA. Then every sub-MTC of $\Rep(L_k(\g))$ has a completely unitary strongly rational realization. 
			\end{thm}
			
			\begin{proof}
				Denote $V=L_k(\g)$. The module category of $V$ has positive categorical dimensions, and simple $V$-modules are labelled by dominant integrable weights $\lambda$ \cite{FZ92}. Their conformal weights are
				\begin{equation}\label{eq:sugawara}
					h_\lambda=\frac{(\lambda,\lambda+2\rho)}{2(k+h^\vee)},
				\end{equation}
				where long roots have squared length two. In particular, $V$ is positive. We use Sawin's classification of closed subsets \cite{S06} (see also \cite[Theorem~3.2]{G25}) for the following discussion. Outside $(\g,k)=(B_r,2)$, $(D_r,2)$, $(E_7,2)$ or $(E_8,2)$, every fusion subcategory of $\Rep(V)$ is pointed or is the centralizer of a pointed subcategory.
				
				Let $\mathcal D\subseteq\Rep(V)$ be a sub-MTC. If $\mathcal D$ is pointed, it is realized by a lattice VOA. If $\mathcal D=C_{\Rep(V)}(\mathcal{P})$ for a pointed subcategory $\mathcal P$, by \cite[Theorem~3.2]{Mu03b}, $C_{\Rep(V)}(\mathcal{D})=\mathcal P$. It follows from Corollary~\ref{cor:pointed} that $\mathcal D$ has a completely unitary strongly rational realization. 
				%The trivial and full subcategories may be realized by $V_{E_8}$ and $V$, respectively.
				
				It remains to consider the extra subsets in Sawin's list. In every additional $B_r$ or $D_r$ level-two subset, the nontrivial object $2\lambda_1$ is degenerate, with twist one \cite[Section~4, pp.~319--322]{S06}. These subcategories are degenerate. The extra subset $\{0,\lambda_1\}$ for $(E_8,2)$ is also degenerate.
				
				For $(E_7,2)$, we use the fundamental-weight numbering of \cite{S06}. The two extra subcategories have simple objects $\{\1,T\}$ and $\{\1,S,J\}$, where
				\[
				T=L_2(E_7;\lambda_6),\qquad
				S=L_2(E_7;\lambda_2),\qquad
				J=L_2(E_7;2\lambda_7).
				\]
				Their fusion rules and conformal weights are
				\begin{equation}\label{eq:e7-data}
					\begin{gathered}
						T\bt_VT\cong\1\oplus T,\qquad
						J\bt_VJ\cong\1,\qquad J\bt_VS\cong S,\qquad
						S\bt_VS\cong\1\oplus J,\\
						h_T=\frac75,\qquad h_S=\frac{21}{16},\qquad h_J=\frac32.
					\end{gathered}
				\end{equation}
				The categorical dimensions are $(1+\sqrt5)/2$, $\sqrt2$, and $1$.
				By the Fibonacci and Ising classification in
				\cite[Sections~5.3--5.4]{RSW09}, these two subcategories are ribbon
				equivalent to $\Rep(L_1(G_2))$ and $\Rep(L_1(B_2))$, respectively.
				$L_1(B_2)$ and $L_1(G_2)$ are completely unitary and strongly rational.
				%This proves Theorem~\ref{thm:applications}\textup{(2)}.
			\end{proof}
			
			Next, we turn our attention to the realization of the sub-MTCs of the module categories of parafermion VOAs of type $A_1$.
			
			\begin{thm}\label{thm:parafermion}
				Let $k$ be a positive integer, $K(\sl_2,k)$ be the corresponding parafermion VOA. Then every sub-MTC of $\Rep(K(\sl_2,k))$ has a completely unitary strongly rational realization. 
			\end{thm}
			
			\begin{proof}
				For $k=1$, the parafermion VOA and its category are trivial.
				
				For $k\geq2$, denote $V=K(\sl_2,k)$. $V$ is completely unitary and strongly rational. We use the module labels and fusion rules of \cite{DW16}. 
				For $0\le i \le k$, $0\le j \le k-1$, we denote the simple $V$-module $M^{i,j}=(i,m)$, where $m=\overline{2j-i}$ means the residue of the integer $2j-i$ modulo $2k$. Then
				\begin{equation}\label{eq:pf-labels}
					0\leq i\leq k,\quad m\in\Z/(2k),\quad m\equiv i\pmod2,
					\qquad (i,m)\cong(k-i,m+k).
				\end{equation}
				There are $k(k+1)/2$ simple modules. The dual of $(i,m)$ is $(i,-m)$, and
				\begin{equation}\label{eq:pf-fusion}
					(i,m)\bt_V(j,n)
					=\bigoplus_{\substack{|i-j|\leq\ell\leq\min(i+j,2k-i-j)\\
							\ell\equiv i+j\ (2)}}(\ell,m+n).
				\end{equation}
				The categorical dimension of $(i,m)$ is $\sin((i+1)\pi/(k+2))/\sin(\pi/(k+2))$, so $(i,m)$ is invertible exactly when $i=0$ or $k$.
				
				%\begin{proof}[Proof of Theorem~\ref{thm:applications}\textup{(3)}]
				Denote $Y=(2,0)$. For a noninvertible simple $X=(i,m)$, we have $1\leq i\leq k-1$ and
				\[
				X\bt_VX^*=\bigoplus_{\ell=0,2,\ldots,2\min(i,k-i)}(\ell,0).
				\]
				In particular, $Y$ is a direct summand of $X\bt_VX^*$. Successive fusion with $Y$ generates all the even labels $(2r,0)$, and these are the only labels occurring in any $X\bt_VX^*$. Hence $\Rep(V)_{\mathrm{ad}}=\langle Y\rangle$. Every nonpointed sub-MTC of $\Rep(V)$ contains $Y$ and therefore contains $\Rep(V)_{\mathrm{ad}}$. By Corollary~\ref{cor:pointed-ad}, every sub-MTC of $\Rep(V)$ has a completely unitary strongly rational realization. 
			\end{proof}

			\section{Sub-MTCs for unitary Virasoro minimal models}\label{sec:virasoro-all}
			
			In this section, we prove that the sub-MTCs of the module categories of unitary Virasoro minimal models have completely unitary strongly
			rational realizations.
			
			Let $M(p,q)=L(c_{p,q},0)$ be a Virasoro VOA where $c_{p,q}=1-6(p-q)^2/(pq)$ with $p,q\geq2$ and $|p-q|=1$. We arrange that
			$p$ is even and $q$ is odd, without requiring $p<q$. The simple module labels have the usual identification
			$X_{r,s}\cong X_{p-r,q-s}$. We choose representatives with
			$1\leq r<p$, $1\leq s<q$, and $s$ odd. Their conformal weights are
			\begin{equation}\label{eq:vir-weight}
				h_{r,s}=\frac{(qr-ps)^2-(p-q)^2}{4pq}.
			\end{equation}
			For $t\geq2$, set
			\[
			I_t(a,b)=\{|a-b|+1,|a-b|+3,\ldots,\min(a+b-1,2t-a-b-1)\}.
			\]
			It follows from \cite{Wa93} that the fusion rules of $M(p,q)$ are
			%C19
			\begin{equation}\label{eq:vir-fusion}
				X_{r,s}\bt_{M(p,q)}X_{t,u}
				=\bigoplus_{a\in I_p(r,t)}\ \bigoplus_{b\in I_q(s,u)}X_{a,b}.
			\end{equation}
			
			We need the following result about the classification of sub-MTCs of the module categories of unitary Virasoro minimal models obtained in \cite{FTXZ25}.
			
			\begin{thm}\label{thm:vir-classification}
				Define the following full subcategories $\mathcal A$ and $\mathcal B$ of $\Rep(M(p,q))$
				\[
				\begin{gathered}
					\operatorname{Irr}(\mathcal A)=\{X_{r,1}:1\leq r<p\},\\
					\operatorname{Irr}(\mathcal B)=\{X_{1,s}:1\leq s<q,\ s\text{ odd}\}.
				\end{gathered}
				\]
				Then we have an equivalence $\Rep(M(p,q))\simeq\mathcal A\bt\mathcal B$ as ribbon categories,
				and its sub-MTCs are exactly
				$\mathrm{Vec}$, $\mathcal A$, $\mathcal B$, and $\Rep(M(p,q))$.
			\end{thm}
			\begin{proof}
				The case $(p,q)=(2,3)$ is clear. If $(p,q)=(4,3)$, then
				$\mathcal B=\mathrm{Vec}$ and $\Rep(M(4,3))=\mathcal A$.
				
				By the fusion rules of Virasoro VOAs \cite{Wa93}, we have $X_{r,1}\bt X_{1,s}\cong X_{r,s}$.
				Since $s$ is odd for $X_{1,s}\in\mathcal B$, we have
				\[
				h_{r,s}-h_{r,1}-h_{1,s}=-\frac{(r-1)(s-1)}{2}\in\Z.
				\]
				It follows from the balancing axiom that $\mathcal A$ and $\mathcal B$
				centralize each other. Since $q$ is odd, each simple $M(p,q)$-module has
				a unique label $(r,s)$ with $s$ odd. Thus, the functor
				$\mathcal A\bt\mathcal B\to\Rep(M(p,q))$ given by
				$X_{r,1}\bt X_{1,s}\mapsto X_{r,s}$ is a ribbon equivalence.
				In particular, both $\mathcal A$ and $\mathcal B$ are nondegenerate.
				
				Let $\mathcal D$ be a fusion subcategory of $\mathcal A\bt\mathcal B$.
				If $q=3$, then $\mathcal B=\mathrm{Vec}$. Suppose $q\geq5$ and
				$\mathcal D$ contains a simple object $Z\bt Y$ with $Y\ne\1$.
				Then by the fusion rules, $X_{1,3}$ is a summand of $Y\bt Y^*$.
				Since $\1$ is a summand of $Z\bt Z^*$, we have
				$\1\bt X_{1,3}\in\mathcal D$. Therefore, the tensor power of
				$X_{1,3}$ generates all $X_{1,s}$ with $s$ odd. Hence
				$\1\bt\mathcal B\subseteq\mathcal D$.
				
				Let $Z'\bt Y'$ be a simple object of $\mathcal D$. Since
				$\1\bt\mathcal B\subseteq\mathcal D$, we have
				$\1\bt(Y')^*\in\mathcal D$. Thus, $\mathcal D$ contains the tensor product
				\[
				(Z'\bt Y')\bt (\1\bt(Y')^*)
				\cong Z'\bt\bigl(Y'\bt(Y')^*\bigr).
				\]
				By the rigidity, $\dim\Hom(\1,Y'\bt(Y')^*)=\dim\End(Y')=1$. Hence the direct summand $Z'\bt\1$ is contained in  $\mathcal D$.
				Let $\mathcal H$ be the full subcategory of $\mathcal A$ consisting of
				objects $Z$ such that $Z\bt\1\in\mathcal D$. If $\mathcal D$ contains
				a simple object $Z\bt Y$ with $Y\not\cong\1$, then the preceding argument
				shows that $\mathcal D=\mathcal H\bt\mathcal B$. If $\mathcal D$ does not contain any simple object $Z\bt Y$ with $Y\not\cong\1$, then $\mathcal D=\mathcal H\bt\mathrm{Vec}$.
					
					Now we consider the possibilities of $\mathcal H$. Denote
					$k=p-2$ and $U_j=X_{j+1,1}$. For $k\geq2$, by the fusion rules, we know
					that $U_0$ and $U_k$ are the only invertible objects of $\mathcal A$.
					$U_2$ is contained in $U_j\bt U_j^*$ for any noninvertible object $U_j$, and generates all objects $U_j$ of even labels. If a nonpointed
					subcategory of $\mathcal A$ also contains an object $U_j$ of an odd label, then the tensor product of $U_j$ and $U_{j-1}$
					contains $U_1$ as a direct summand, which generates the objects of $\mathcal A$ of every label. Hence the only possibilities of $\mathcal H$
					are $\mathrm{Vec}$, $\langle U_k\rangle$, the even-label subcategory,
					and $\mathcal A$.
				The simple current $J=U_k$ acts by $J\bt X_{r,1}=X_{p-r,1}$, and its double braiding
				with $X_{r,1}$ is $(-1)^{r-1}$ by \eqref{eq:vir-weight}.
				Since $p$ is even, $J$ is transparent both in $\langle J\rangle$ and
				in the even-label subcategory. These categories are degenerate. Thus,
				$\mathcal A$ has only the trivial and the whole sub-MTCs, which proves
				the assertion.
			\end{proof}
			
			%\subsection{Realization of the factors}
			
			%The unitary series admits a uniform realization argument. 
			Reverse realization for the module categories of unitary Virasoro minimal models and simple affine VOAs of type $A$ at positive integral levels is established in \cite[Theorem~5.4 and Theorem 5.7]{DLRW26}. For the discussion below, we give a direct completely unitary strongly rational realization of the required reverse categories of the module categories of simple affine VOAs of type $A_1$ at positive integral levels from symplectic level-rank duality.
			
			\begin{lm}\label{lem:reverse-sl2}
				Let $k$ be a positive integer, then $\Rep(L_k(\sl_2))^{\mathrm{rev}}$ has a completely unitary strongly rational realization.
			\end{lm}
			\begin{proof}
				%For $k=1$, by \cite[Example 4.4]{DNR25}, $\Rep(L_k(\sl_2))^{\mathrm{rev}}$ is ribbon equivalent to $\Rep(V_{E_7})$. For $k\ge 2$, 
				Denote $\mathcal Q_k=\Rep(L_1(\mathfrak{sp}_{2k}))$, and denote $Z_j$ for the simple object in $\mathcal Q_k$ of highest weight $\omega_j$, $0\leq j\leq k$, with $\omega_0=0$. Let $\mathcal T=\Rep(V_{D_8})$, where $V_{D_8}$ is the lattice VOA corresponding to the root lattice of the simple Lie algebra of type $D_8$. Its four simple objects $\1,\varepsilon,s,t$ are invertible, with conformal weights $0,1/2,1,1$, respectively \cite{D93,DL93}. The object $\varepsilon$ is a fermion, which means that the
				subcategory of $\mathcal T$ generated by $\varepsilon$ is equivalent to the category of super vector spaces as a braided fusion category; its double braiding with $s$ and $t$ is $-1$.
				
				It follows from \cite[Theorem~4.1 and Section 2.5]{ORS20} that $\Rep(L_k(\sl_2))^{\mathrm{rev}}$ is braided equivalent to the full subcategory
				\[
				\mathcal G_k\subseteq\mathcal Q_k\bt\mathcal T,
				\qquad
				\operatorname{Irr}(\mathcal G_k)=
				\{Z_j\bt\varepsilon^{j\bmod2}:0\leq j\leq k\}.
				\]
				Indeed, the parity modification of the braiding in that theorem is realized by tensoring odd objects with a fermion. The Sugawara formula gives
				\[
				h_{Z_j}=\frac j2-\frac{j(j+2)}{4(k+2)},\qquad
				h_{Z_j}+h_{\varepsilon^{j\bmod2}}
				\equiv-\frac{j(j+2)}{4(k+2)}\pmod\Z.
				\]
				So this braided equivalence preserves twists. Thus, $\Rep(L_k(\sl_2))^{\mathrm{rev}}$ is ribbon equivalent to $\mathcal G_k$ and $\mathcal G_k$ is a sub-MTC of $\mathcal Q_k\bt\mathcal T\simeq \Rep(L_1(\mathfrak{sp}_{2k})\otimes V_{D_8})$.
				
				Since $Z_k\ot Z_j=Z_{k-j}$, by the preceding weight formula, the double braiding of $Z_k$ with $Z_j$ is $(-1)^j$. Hence, the four invertible objects
				\[
				\1\bt\1,\qquad\1\bt\varepsilon,\qquad Z_k\bt s,\qquad Z_k\bt t
				\]
				centralize $\mathcal G_k$. They exhaust the centralizer because
				\[
				\FPdim(C_{\mathcal Q_k\bt\mathcal T}(\mathcal G_k))=
				\frac{\FPdim(\mathcal Q_k)\FPdim(\mathcal T)}{\FPdim(\mathcal G_k)}=4.
				\]
				Therefore, $C_{\mathcal Q_k\bt\mathcal T}(\mathcal G_k)$ is pointed. Since $L_1(\mathfrak{sp}_{2k})\ot V_{D_8}$ is a completely unitary strongly rational VOA, by Corollary~\ref{cor:pointed}, $\mathcal G_k$ has a completely unitary strongly rational realization. So $\Rep(L_k(\sl_2))^{\mathrm{rev}}$ has a completely unitary strongly rational realization.
			\end{proof}
			
			\begin{thm}\label{thm:vir-unitary}
				For $m\ge 2$, every sub-MTC of $\Rep(M(m,m+1))$ has a completely unitary strongly rational realization. 
			\end{thm}
			
			\begin{proof}
				The case $m=2$ is trivial. Assume $m\geq3$, put $k=m-2$, and let $X_j$ be the irreducible module of $L_k(\sl_2)$ of conformal weight $j(j+2)/(4(k+2))$. Let $\mathcal P_+=\Rep(L_1(\sl_2))$ with nonunit simple module $a$, then $\theta_a=i$. The ribbon equivalence of \cite[Theorem~7.1]{C19}, specialized to $u=m,v=1$, is
				\begin{equation}\label{eq:vir-coset-graph}
					X_{1,j+1}^{(m+1,m)}\longmapsto X_j\bt a^{j\bmod2}.
				\end{equation}
				The equivalence is between the full subcategory of $\Rep(M(m+1,m))\simeq \Rep(W_{-2+\frac{m+1}{m}}(\sl_2))$
				and the full subcategory of $\Rep(L_k(\sl_2))\bt\mathcal P_+$ specified by these simple objects \cite{A15,A16}. 
				%The theorem supplies the braided tensor equivalence with twists; no reconstruction from modular data is used here.
				
				Suppose first that $m$ is odd. In Theorem~\ref{thm:vir-classification}, take $p=m+1$ and $q=m$. Restricting \eqref{eq:vir-coset-graph} to even $j$,
				then the sub-MTC $\mathcal B$ of $\Rep(M(m+1,m))$ is ribbon equivalent to the even-label subcategory of $\Rep(L_k(\sl_2))$. By Theorem~\ref{thm:affine}, $\mathcal B$ has a completely unitary strongly rational realization. Denote the category $\Rep(L_1(\mathfrak{sp}_{2k}))$ by $\mathcal Q_k$. Then, by \cite[Theorem~4.1]{ORS20} and the proof of Lemma~\ref{lem:reverse-sl2}, $\mathcal B^{\mathrm{rev}}$ is ribbon equivalent to the full subcategory of $\mathcal Q_k$ whose simple objects have even labels.
				Then by Theorem~\ref{thm:affine}, $\mathcal B^{\mathrm{rev}}$ has a completely unitary strongly rational VOA realization. Since $\mathcal B=C_{\Rep(M(m+1,m))}(\mathcal A)$, then by Proposition~\ref{thm:main}, $\mathcal A$ has a completely unitary strongly rational VOA realization.
				
				Now assume that $m$ is even. Interchanging the minimal-model parameters in \eqref{eq:vir-coset-graph} gives an identification of  the sub-MTC $\mathcal A$ for $p=m,q=m+1$ with
				\[
				\mathcal H=\langle X_j\bt a^{j\bmod2}:0\leq j\leq k\rangle
				\subseteq\Rep(L_k(\sl_2))\bt\mathcal P_+,
				\]
				where $k$ is even. The invertible object $X_k$ has double braiding $(-1)^j$ with $X_j$, so $X_k\bt a$ centralizes $\mathcal H$. The centralizer of $\mathcal H$ in $\Rep(L_k(\sl_2))\bt\mathcal P_+$ has Frobenius-Perron dimension two and is therefore $\langle X_k\bt a\rangle$. The double braiding of $X_k\bt a$ with itself is $-1$, so $\langle X_k\bt a\rangle$ is a pointed sub-MTC of $\Rep(L_k(\sl_2))\bt\mathcal P_+$. By Corollary~\ref{cor:pointed}, $\mathcal A$ has a completely unitary strongly rational realization.
				To realize the reverse of $\mathcal A$, we take the completely unitary strongly rational VOA $R_k$ constructed in Lemma~\ref{lem:reverse-sl2} which realizes $\Rep(L_k(\sl_2))^{\mathrm{rev}}$. 
				
				By \cite[Example 4.4]{DNR25}, $\mathcal P_+^{\mathrm{rev}}$ is ribbon equivalent to $\Rep(V_{E_7})$. Under the product ribbon equivalence, $\mathcal H^{\mathrm{rev}}$ is a sub-MTC of $\Rep(R_k\ot V_{E_7})$ with the same pointed centralizer, with its ribbon structure reversed. By Corollary~\ref{cor:pointed}, $\mathcal A^{\mathrm{rev}}$ has a completely unitary strongly rational realization. It follows from Proposition~\ref{thm:main} that $\mathcal B$ has a completely unitary strongly rational realization.
				
				In both cases, by Theorem~\ref{thm:vir-classification}, the sub-MTCs are only $\mathrm{Vec}$, $\mathcal A$, $\mathcal B$, and the whole category. Each has a completely unitary strongly rational realization, as required.
			\end{proof}
			
			For $m\geq4$, the two nontrivial sub-MTCs have ranks $m-1$ and $m/2$ if $m$ is even, and ranks $m$ and $(m-1)/2$ if $m$ is odd. Thus, the theorem includes nontrivial sub-MTCs of unbounded rank. 
			%The proof uses the coset and level-rank equivalences \cite{C19,ORS20} together with the centralizer cancellation.

			%----------------------------------------------------------------------------------
			
			%\newpage

			\section{A signed ribbon obstruction}\label{sec:obstruction}
			
			We now prove the obstruction theorem and explain why the unitary
			restriction cannot simply be removed. The realizing VOA is allowed to
			be nonunitary in this section. Strong rationality remains essential to the argument.
			
			%\subsection{conformal weights of order-two simple currents}
			
			Let $V$ be a strongly rational vertex operator algebra, the irreducible $V$-module $M$ is called a simple current if $M\boxtimes_V N$ is irreducible again for any irreducible module $N$.
			
			\begin{lm}\label{lem:fermion}
				Let $V$ be strongly rational and let $J$ be a nontrivial simple current with $J\bt_VJ\cong V$. If its braiding with itself is $c_{J,J}=-\id$, then $h_J>0$.
			\end{lm}
			\begin{proof}
				Balancing gives $\theta_J^2=1$, so $h=h_J\in\frac12\Z$. By \cite[Theorem~3.9]{CKL20}, there is a vertex operator superalgebra
				\[
				A=V\oplus J,\qquad A^{\overline0}=V,\quad A^{\overline1}=J.
				\]
				%Note that the extension theorem does not assume $h>0$: 
				The grading of $A$ is lower bounded and half-integral.
				%, and $A$ need not be of CFT-type.
				
				Suppose that $h\leq0$. Since $V\cong V'$ and $J\cong J'$, it follows from \cite[Proposition~4.1]{CKL20} that the contragredient pairing gives bottom vectors $a,b\in J_h$ for which the vacuum coefficient of an intertwining operator of type $\binom{V}{J\ J}$ is nonzero. 
				%This pairing is on the $V$-module $J$, and requires no invariant form on $A$. 
				The intertwining space is one-dimensional, and the multiplication of $A$ on $J\ot J$ is nonzero. After scaling $b$, we therefore have
				\begin{equation}\label{eq:vacuum}
					a_m b=\1,\qquad m=2h-1\in\Z_{\leq-1}.
				\end{equation}
				Here and below we are considering the components of $Y_A(a,z)=\sum_n a_nz^{-n-1}$.
				
				For every integer $n\geq0$, by the weight of $a_na$,
				\[
				a_na\in V_{2h-n-1}=0.
				\]
				Consequently the supercommutator formula gives
				\[
				2a_m a_m=[a_m,a_m]_+
				=\sum_{n\geq0}\binom{m}{n}(a_na)_{2m-n}=0.
				\]
				Applying $a_m$ to \eqref{eq:vacuum} yields $a_m\1=0$. Set $r=-2h\in\Z_{\geq0}$, so $m=-r-1$, and write $D=L(-1)$. By the creation and derivative identities, we have
				\[
				a_m\1=\frac{D^ra}{r!}=0,
				\qquad
				(D^ra)_{-1}=r!a_{-r-1}=r!a_m.
				\]
				Hence $a_m=0$, contradicting \eqref{eq:vacuum}. Thus, $h=h_J>0$.
			\end{proof}
			
			\begin{samepage}
				The following proposition shows that an order-two simple current of a strongly rational VOA must have positive conformal weight.
				A similar result was also proved by Dong, Sun and Wang in \cite[Theorem~3]{DSW26} using a different method.
				
				\begin{prop}\label{thm:current}
					Every nontrivial order-two simple current of a strongly rational VOA has strictly positive conformal weight.
				\end{prop}
			\end{samepage}
			\begin{proof}
				Let $J\bt_VJ\cong V$ and suppose $h_J<0$. Since $d_J^2=d_{J\bt_VJ}=1$, we have $d_J\in\{1,-1\}$. It follows from \cite[Theorem~1.3]{CKL20} that $c_{J,J}d_J=\theta_J$. By the balancing axiom,
				\[
				1=\theta_{J\bt_VJ}=c_{J,J}^2\theta_J^2=\theta_J^4.
				\]
				Hence $4h_J\in\Z_{\leq-1}$.
				
				Let $I=M(3,4)$ be a Virasoro VOA and let $\psi$ be an $I$-module with $h_\psi=1/2$, $d_\psi=1$, and $\theta_\psi=-1$ \cite[Example 4.20]{DJX13}. The tensor product VOA $V^{\ot4}\ot I$ is strongly rational, and its module category is ribbon equivalent to the Deligne product of the module categories of the components. The conformal weights of the modules of $V^{\ot4}\ot I$ are the sums of the conformal weights of their components. Moreover, the fusion rules, categorical dimensions, and twists of the modules of $V^{\ot4}\ot I$ are the multiplications of those of their components. The $V^{\ot4}\ot I$-module
				\[
				K=J\ot J\ot J\ot J\ot\psi
				\]
				is an order-two simple current with
				\[
				d_K=1,\qquad \theta_K=-1,\qquad h_K=4h_J+\frac12<0.
				\]
				It follows from \cite[Theorem~1.3]{CKL20} that $c_{K,K}d_K=\theta_K$ and $c_{K,K}=-1$. By Lemma~\ref{lem:fermion}, there is a contradiction. Thus, $h_J\ge 0$.
				
				Now assume that $h_J=0$. Then $\theta_J=1$ and $c_{J,J}=\pm1$. It follows from Lemma~\ref{lem:fermion} that $c_{J,J}=1$. Hence, by \cite[Theorem~3.9]{CKL20}, there is a VOA extension $A=V\oplus J$. Its weights are nonnegative, although $A_0$ need not be one-dimensional. The vacuum coefficient on $J_0\ot J_0$ is a nonzero bilinear form, by the same contragredient argument as above, and skew-symmetry makes it symmetric. Therefore, there exists $a\in J_0$ such that
				\[
				a_{-1}a=\lambda\1,\qquad\lambda\ne0.
				\]
				For $n\geq0$, we have $a_na\in V_{-n-1}=0$. By the commutator formula, $[a_m,a_n]=0$ for all integers $m,n$. In particular,
				\[
				a_{-1}Da=a_{-1}a_{-2}\1=a_{-2}a_{-1}\1=a_{-2}a.
				\]
				Therefore,
				\[
				0=D(a_{-1}a)=a_{-2}a+a_{-1}Da=2a_{-2}a.
				\]
				By commuting the two operators, we have
				\[
				0=a_{-1}a_{-2}a=a_{-2}a_{-1}a=\lambda Da.
				\]
				Thus, $Da=0$. That is, $a$ is a vacuum-like vector of the $V$-module $J$. By \cite[Proposition~4.1.1]{Li96}, the linear map
				\[
				V\longrightarrow J,\qquad v\longmapsto v_{-1}a,
				\]
				is a homomorphism of $V$-modules. It is nonzero, since $\1_{-1}a=a\ne0$. As $V$ and $J$ are simple, it is an isomorphism, which contradicts $J\not\cong V$. Therefore, $h_J>0$.
			\end{proof}
			
			%Note that the tensor powers in this proof are external tensor products, not fusion powers over $V$. The proof does not use positivity of the other simple modules. It uses the CFT-type property of $V$, but neither the CFT-type property of the auxiliary extension $A$ nor an invariant form on $A$.
			
			%\subsection{A genus-one obstruction}
			
			Let $M_i$ run over the simple modules of a strongly rational VOA $V$ and denote
			\[
			\chi_i(\tau)=\operatorname{tr}_{M_i}q^{L(0)-c/24}.
			\]
			Since the central charge $c$ and all conformal weights of the irreducible modules of $V$ are rational, these functions are strictly positive at $\tau=it$ for $t>0$. It follows from \cite{DLM00} that they satisfy
				\begin{equation}\label{eq:S}
					\chi_i(-1/\tau)=\sum_jS_{ij}\chi_j(\tau).
				\end{equation}
				Here $S$ is the matrix on the genus-one one-point functions which is specialized to characters.
				%we do not assume that the characters are linearly independent. 
				Let $\widetilde S_{ij}$ be the categorical trace of the double braiding of $M_i$ and $M_j$, and let $i^*$ be the index satisfying $M_{i^*}\cong M_i'$. It follows from \cite[Theorem~4.5]{H08} that $S_{ij}/S_{00}=\widetilde S_{i^*j}$, which can also be seen in \cite[proof of Theorem~3.10]{DLN15}. Moreover, by \cite[Corollary~3.6]{DLN15}, $S$ is unitary. 
			Note that the unitarity of $S$ does not require the unitarity of the VOA.
			
			\begin{lm}\label{lem:minimal}
				Suppose a column $S_{\bullet v}$ is strictly positive. Then $h_{M_v}=\min_i h_{M_i}$.
			\end{lm}
			\begin{proof}
				Set $h_* =\min_i h_{M_i}$ and let $b_i=\dim(M_i)_{h_*}$, interpreted as zero when $h_{M_i}>h_*$. Thus $b\ne0$ has nonnegative entries. By \eqref{eq:S},
				\[
				\lim_{t\to 0^+}
				e^{-2\pi(c/24-h_*)/t}\chi_i(it)=(Sb)_i.
				\]
				It follows that $u=Sb$ is nonnegative, and $u\ne0$ since $S$ is invertible. If $b_v=0$, by the unitarity of $S$,
				\[
				0=\langle Se_v,Sb\rangle=\langle S_{\bullet v},u\rangle>0,
				\]
				a contradiction. So $h_{M_v}=\min_i h_{M_i}$. This is also the minimal-weight argument of \cite[Fact~2]{G03}. %Note that the minimum is not required to be unique.
			\end{proof}
			
			\begin{thm}\label{thm:obstruction}
				Let $\mathcal C$ be a MTC whose underlying fusion
				category is pseudo-unitary. If $\mathcal C$ is ribbon equivalent to
				$\Rep(U)$ for a strongly rational VOA $U$, then its spherical structure
				is the canonical positive one. Equivalently, for any simple object $X\in \mathcal C$,
				\[
				d_X=\FPdim(X).
				\]
				Moreover, every simple $U$-module has nonnegative conformal weight.
			\end{thm}
			
			\begin{proof}
				Let $d_X=\eta_X\FPdim(X)$ compare the given spherical structure with the canonical positive one.
				A pseudo-unitary fusion category has its canonical positive spherical structure \cite[Proposition~8.23]{ENO05}. The ratio $\phi$ of two spherical structures is a tensor automorphism of the identity functor of $\mathcal C$. Since $\1\subseteq X\ot X^*$, we have $\phi_X\phi_{X^*}=1$. It follows from the sphericity of both structures that $\phi_Xd_X=\phi_{X^*}d_{X^*}=\phi_{X^*}d_X$. Hence $\phi_X=\phi_{X^*}$ takes values in $\{1,-1\}$. By \cite[Proposition~3.9 and the proof of Theorem~6.2]{GN08}, the tensor automorphisms of the identity functor are identified with invertible objects through double braiding. Hence there is a unique invertible object $v$ such that for any simple object $X$,
				\begin{equation}\label{eq:sign}
					c_{X,v}c_{v,X}=\eta_X\id_{v\ot X},
					%\qquad(X\text{ simple}),
				\end{equation}
				and $v^2\cong\1$.
				
				Suppose $\mathcal C\simeq\Rep(U)$. By Huang's identification, $S_{Xv}/S_{00}=\widetilde S_{X^*v}$ is the categorical trace of \eqref{eq:sign} with $X$ replaced by $X^*$. Since $\eta_{X^*}=\eta_X$ and $d_{X^*}=d_X$, we have
				\begin{equation}\label{eq:column}
					S_{Xv}=S_{00}\eta_{X^*}d_{X^*}d_v
					=S_{00}d_v\FPdim(X).
				\end{equation}
				This column has a common nonzero scalar times strictly positive entries. Set $x=(\chi_j(\mathrm{i}))_j$, a strictly positive real vector. Since $Sx=x$ and $S$ is unitary,
				\[
				\langle Se_v,x\rangle=\langle Se_v,Sx\rangle=x_v>0.
				\]
				Together with \eqref{eq:column}, this forces the common scalar to be positive real. By Lemma~\ref{lem:minimal}, $h_v=\min_i h_i\leq h_U=0$. If $v\ne\1$, this contradicts Proposition~\ref{thm:current}. Thus $v\cong\1$. So $\eta_X=1$ for all $X$ and $\min_i h_i=0$. 
			\end{proof}
			
			%Note that pseudo-unitarity is a property of the underlying fusion category: it admits the canonical spherical structure with positive dimensions. We do not assume that the given ribbon structure is this canonical one; this is precisely the conclusion of Theorem~\ref{thm:obstruction-intro}.
			
			%\subsection{A nonunitary counterexample}
			
			\begin{coro}
				A pointed MTC has a strongly rational ribbon realization if and only if the categorical dimension of every simple object is positive.
			\end{coro}
			
			\begin{proof}
				It follows from \cite[Proposition~8.24]{ENO05} that any pointed MTC is pseudo-unitary. If the categorical dimension of every simple object is positive, by \cite[Proposition~8.2]{DNR25}, the pointed MTC has a strongly rational ribbon realization. Conversely, if the pointed MTC has a strongly rational ribbon realization, by Theorem \ref{thm:obstruction}, the categorical dimension of every simple object is positive.
			\end{proof}
			
			A counterexample is verified below.
			
			\begin{thm}\label{thm: counterexample-1}
				Let $\mathcal S$ be the full subcategory of $\Rep(M(3,5))$ with simple
				objects $\1$ and $J=X_{2,1}$. Then $\mathcal S$ is a MTC, with
				\[
				J\bt_{M(3,5)}J\cong\1,\qquad d_J=-1,\qquad\theta_J=-i,
				\]
				and there is no strongly rational VOA $U$ such that
				$\mathcal S\simeq\Rep(U)$ as ribbon categories.
			\end{thm}
			
			\begin{proof}
				The Virasoro minimal model $M(3,5)=L(-3/5,0)$ is strongly rational.
				Its simple current $J=X_{2,1}$ has $h_J=\frac34$ and $\theta_J=-i$. It follows from \cite{Wa93} that $J^2=\1$. By \cite[Section 4.1]{CKL20} and \cite[Section 4.4.3]{CKM24}, $d_J=-1$.
				The double braiding of $J$ with itself is $\theta_J^{-2}=-1$, so the full subcategory
				$\mathcal S$ on $\1,J$ is nondegenerate. Its underlying fusion
				category is pseudo-unitary, whereas its spherical
				structure has $d_J=-1$. Theorem~\ref{thm:obstruction} rules out a strongly
				rational ribbon realization of $\mathcal S$.
			\end{proof}
			
			More generally, Theorem~\ref{thm:obstruction} excludes 
			%every signed semion category, with $g^2=\1$, $d_g=-1$, and $\theta_g=\pm i$, and 
			every signed Ising category, with $d_\sigma=-\sqrt2$ \cite[Section 5.3.4 and Section 5.4]{RSW09}. By \cite[Proposition~8.24]{ENO05}, in the Ising case
			the underlying fusion category is pseudo-unitary.
			
			%The positive value $h_J=3/4$ belongs to the ambient four-module
			%minimal model. In a standalone realizer of $\mathcal S$, the
			%positive-column argument would instead force the nonvacuum current
			%to have minimum weight, hence negative weight because its twist is
			%$-i$. This contradicts Proposition~\ref{thm:current}.
			
			The conclusion is that some nonunitary MTCs have
			no strongly rational ribbon realization. 
			It is not a statement about all
			nonunitary categories: for example, the Yang--Lee category is realized
			by $M(2,5)$ \cite[Section 4]{MR10}. 
			%Nor is it a statement about arbitrary VOAs without the
			%strong-rationality hypotheses. Shifted lattice VOAs may fail CFT type
			%or self-contragredience; they do not all fail CFT type
			%\cite[Section~5]{DM06}.
			
			Finally, the underlying braided category of the MTC $\mathcal S$ in Theorem \ref{thm: counterexample-1} is braided equivalent to the module category of
			$L_1(\mathfrak{sl}_2)$, whose canonical ribbon structure has
			$d_g=1$ and $\theta_g=i$ \cite[Section 5.3.1]{RSW09}. Thus this obstruction does not affect
			reconstruction formulated only up to braided equivalence, or
			restricted to unitary MTCs.


\begin{thebibliography}{CGGH23}
				
				\bibitem[ABD04]{ABD04} 
				T. Abe, G. Buhl and C. Dong, Rationality, regularity, and $C_2$-cofiniteness, Trans. Amer. Math. Soc. {\bf 356} (2004), 3391--3402.
				
				%\bibitem{Arakawa 2} 
				%T. Arakawa, Representation theory of $W$-algebras, Invent. Math. {\bf 169} (2007), 219--320.
				
				\bibitem[A15]{A15} 
				T. Arakawa, Rationality of $W$-algebras: principal nilpotent cases, Ann. of Math. (2) {\bf 182} (2015), 565--604.
				
				\bibitem[A16]{A16} 
				T. Arakawa, Introduction to $W$-algebras and their representation theory, arXiv: 1605.00138v2.
				
				%\bibitem{Arakawa 1} 
				%T. Arakawa, T. Creutzig and A.~R. Linshaw, $W$-algebras as coset vertex algebras, Invent. Math. {\bf 218} (2019), 145--195.
				
				\bibitem[ALY19]{ALY19} T.\,Arakawa, C.\,H.\,Lam, and H.\,Yamada,
				Parafermion vertex operator algebras and $W$-algebras,
				{\em Trans. Amer. Math. Soc.} {\bf 371} (2019), 4277--4301.
				\href{https://arxiv.org/abs/1701.06229}{arXiv:1701.06229}.
				
				\bibitem[B86]{B86} 
				R.~E. Borcherds, Vertex algebras, Kac-Moody algebras, and the Monster, Proc. Nat. Acad. Sci. U.S.A. {\bf 83} (1986), 3068--3071.
				
				\bibitem[CGGH23]{CGGH23} S.\,Carpi, T.\,Gaudio, L.\,Giorgetti, and R.\,Hillier,
				\textit{Haploid algebras in $C^*$-tensor categories and the Schellekens list},
				Comm. Math. Phys. \textbf{402} (2023), 169--212; \eprint{2211.12790v3}.
				
				\bibitem[C19]{C19} T.\,Creutzig,
				Fusion categories for affine vertex algebras at admissible levels,
				{\em Selecta Math. (N.S.)} {\bf 25} (2019), Paper No.~27.
				\href{https://arxiv.org/abs/1807.00415}{arXiv:1807.00415}.
				
				\bibitem[CG17]{CG17} T.\,Creutzig and T.\,Gannon,
				\textit{Logarithmic conformal field theory, log-modular tensor categories and modular forms},
				J. Phys. A: Math. Theor. \textbf{50} (2017), 404004; \eprint{1605.04630}.
				
				\bibitem[CHY18]{CHY18} T.\,Creutzig, Y.-Z.\,Huang, and J.\,Yang, Braided tensor categories of admissible modules for affine Lie algebras, {\em Comm. Math. Phys.} {\bf 362} (2018), no.~3, 827--854.
				
				\bibitem[CKL20]{CKL20} T. Creutzig, S. Kanade, and A. R. Linshaw, \textit{Simple current extensions beyond semi-simplicity}, Commun. Contemp. Math. \textbf{22} (2020), 1950001; \eprint{1511.08754}.
				
				\bibitem[CKM22]{CKM22} T.\,Creutzig, S.\,Kanade, and R.\,McRae,
				Gluing vertex algebras,
				{\em Adv. Math.} {\bf 396} (2022), Paper No.~108174.
				\href{https://arxiv.org/abs/1906.00119v2}{arXiv:1906.00119v2}.
				
				\bibitem[CKM24]{CKM24} T.\,Creutzig, S.\,Kanade, and R.\,McRae,
				Tensor categories for vertex operator superalgebra extensions,
				{\em Mem. Amer. Math. Soc.} {\bf 295} (2024), no.~1472.
				\href{https://arxiv.org/abs/1705.05017v2}{arXiv:1705.05017v2}.
				
				\bibitem[DMNO13]{DMNO13} A.\,Davydov, M.\,M\"uger, D.\,Nikshych, and V.\,Ostrik,
				The Witt group of non-degenerate braided fusion categories,
				{\em J. Reine Angew. Math.} {\bf 677} (2013), 135--177.
				\href{https://arxiv.org/abs/1009.2117}{arXiv:1009.2117}.
				
				\bibitem[D93]{D93} 
				C. Dong, Vertex algebras associated with even lattices, J. Algebra {\bf 161} (1993), 245--265.
				
				\bibitem[DJX13]{DJX13} 
				C. Dong, X. Jiao and F. Xu, Quantum dimensions and quantum Galois theory, Trans. Amer. Math. Soc. {\bf 365} (2013), 6441--6469.
				
				\bibitem[DL93]{DL93} 
				C. Dong and J. Lepowsky, {\it Generalized vertex algebras and relative vertex operators}, Progress in Mathematics, 112, Birkh\"auser Boston, Boston, MA, 1993.
				
				\bibitem[DLRW26]{DLRW26} C.\,Dong, B.\,Li, L.\,Ren, and Y.\,Wang,
				\textit{Reverse Module Categories of Vertex Operator Algebras},
				preprint (2026), \eprint{2610.26907}.
				
				\bibitem[DLM97]{DLM97}
				C. Dong, H. Li and G. Mason, Regularity of rational vertex operator algebras, Adv. Math. {\bf 132} (1997), 148--166.
				
				\bibitem[DLM98]{DLM98} 
				C. Dong, H. Li and G. Mason, Twisted representations of vertex operator algebras, Math. Ann. {\bf 310} (1998), 571--600.
				
				\bibitem[DLM00]{DLM00} C.\,Dong, H.\,Li, and G.\,Mason, \textit{Modular-invariance of trace functions in orbifold theory and generalized Moonshine}, Comm. Math. Phys. \textbf{214} (2000), 1--56; \eprint{q-alg/9703016}.
				
				\bibitem[DL14]{DL14} C.\,Dong and X.\,Lin,
				\textit{Unitary vertex operator algebras},
				J. Algebra \textbf{397} (2014), 252--277; \eprint{1308.2361}.
				
				\bibitem[DLN15]{DLN15} C.\,Dong, X.\,Lin, and S.-H.\,Ng, \textit{Congruence property in conformal field theory}, Algebra Number Theory \textbf{9} (2015), 2121--2166; \eprint{1201.6644}.
				
				%\bibitem[DM06]{DM06} C.\,Dong and G.\,Mason, \textit{Shifted vertex operator algebras}, Math. Proc. Cambridge Philos. Soc. \textbf{141} (2006), 67--80; \eprint{math/0411526}.
				
				\bibitem[DNR25]{DNR25} C.\,Dong, S.-H.\,Ng, and L.\,Ren, \textit{Orbifolds and minimal modular extensions}, Adv. Math. \textbf{462} (2025), Paper No.~110103; \eprint{2108.05225}.
				
				\bibitem[DSW26]{DSW26} C.\,Dong, K.\,Sun, and H.\,Wang, \textit{Holomorphic integer-graded vertex operator superalgebras are purely even}, preprint (2026), \eprint{2611.12417}.
				
				\bibitem[DW16]{DW16} C.\,Dong and Q.\,Wang,
				Quantum dimensions and fusion rules for parafermion vertex operator algebras,
				{\em Proc. Amer. Math. Soc.} {\bf 144} (2016), 1483--1492.
				\href{https://arxiv.org/abs/1411.7429}{arXiv:1411.7429}.
				
				\bibitem[DGNO10]{DGNO10} V.\,Drinfeld, S.\,Gelaki, D.\,Nikshych, and V.\,Ostrik,
				On braided fusion categories I,
				{\em Selecta Math. (N.S.)} {\bf 16} (2010), 1--119.
				\href{https://arxiv.org/abs/0906.0620}{arXiv:0906.0620}.
				
				\bibitem[EGNO15]{EGNO15} 
				P.~I. Etingof, S. Gelaki, D.~A. Nikshych and V. Ostrik, {\it Tensor categories}, Mathematical Surveys and Monographs, 205, Amer. Math. Soc., Providence, RI, 2015.
				
				\bibitem[ENO05]{ENO05} P. Etingof, D. Nikshych, and V. Ostrik, \textit{On fusion categories}, Ann. of Math. \textbf{162} (2005), 581--642; \eprint{math/0203060}.
				
				\bibitem[EG22]{EG22} D. E. Evans and T. Gannon, \textit{Reconstruction and local extensions for twisted group doubles, and permutation orbifolds}, Trans. Amer. Math. Soc. \textbf{375} (2022), 2789--2826; \eprint{1804.11145}.
				
				\bibitem[FTXZ25]{FTXZ25} Q.\,Fang, Y.\,Teng, Y.\,Xiao, and W.\,Zheng,
				Sub-structure in module category of Virasoro vertex operator algebras $L(c_{p,q},0)$,
				\href{https://arxiv.org/abs/2512.23980}{arXiv:2512.23980} (2025).
				
				\bibitem[FHL93]{FHL93}
				I.~B. Frenkel, Y.-Z. Huang and J. Lepowsky, On axiomatic approaches to vertex operator algebras and modules, Mem. Amer. Math. Soc. {\bf 104} (1993), {\rm viii}+64 pp.
				
				\bibitem[FLM88]{FLM88}
				I.~B. Frenkel, J. Lepowsky and A. Meurman, {\it Vertex operator algebras and the Monster}, Pure and Applied Mathematics, 134, Academic Press, Boston, MA, 1988.
				
				\bibitem[FZ92]{FZ92}
				I.~B. Frenkel and Y. Zhu, Vertex operator algebras associated to representations of affine and Virasoro algebras, Duke Math. J. {\bf 66} (1992), 123--168.
				
				\bibitem[FFRS06]{FFRS06} J.\,Fr\"ohlich, J.\,Fuchs, I.\,Runkel, and C.\,Schweigert,
				Correspondences of ribbon categories,
				{\em Adv. Math.} {\bf 199} (2006), 192--329.
				\href{https://arxiv.org/abs/math/0309465}{arXiv:math/0309465}.
				
				\bibitem[G03]{G03} T. Gannon, \textit{Comments on nonunitary conformal field theories}, Nuclear Phys. B \textbf{670} (2003), 335--358; \eprint{hep-th/0305070}.
				
				\bibitem[G25]{G25} T.\,Gannon,
				Exotic quantum subgroups and extensions of affine Lie algebra VOAs---part I,
				\href{https://arxiv.org/abs/2301.07287v2}{arXiv:2301.07287v2} (2025).
				
				\bibitem[GR24]{GRi24} T.\,Gannon and A.\,Riesen,
				Orbifolds of pointed vertex operator algebras I,
				\href{https://arxiv.org/abs/2410.00809}{arXiv:2410.00809}.
				
				\bibitem[GN08]{GN08} S. Gelaki and D. Nikshych, \textit{Nilpotent fusion categories}, Adv. Math. \textbf{217} (2008), 1053--1071; \eprint{math/0610726}.
				
				\bibitem[Gui19]{Gui19} B. Gui, Unitarity of the modular tensor categories associated to unitary vertex operator algebras, II, Comm. Math. Phys. {\bf 372} (2019), 893--950.
				
				\bibitem[Gui22]{Gui22} B.\,Gui,
				\textit{Q-systems and extensions of completely unitary vertex operator algebras},
				Int. Math. Res. Not. IMRN \textbf{2022}, no.~10, 7550--7614;
				\eprint{1908.03484v3}.
				
				\bibitem[H08]{H08} Y.-Z. Huang, \textit{Rigidity and modularity of vertex tensor categories}, Commun. Contemp. Math. \textbf{10} (2008), suppl.~1, 871--911; \eprint{math/0502533v2}.
				
				\bibitem[HKL15]{HKL15} Y.-Z.\,Huang, A.\,Kirillov Jr., and J.\,Lepowsky,
				Braided tensor categories and extensions of vertex operator algebras,
				{\em Comm. Math. Phys.} {\bf 337} (2015), 1143--1159.
				\href{https://arxiv.org/abs/1406.3420}{arXiv:1406.3420}.
				
				\bibitem[Ho03]{Ho03} G. H\"ohn, \textit{Genera of vertex operator algebras and three-dimensional topological quantum field theories}, in \textit{Vertex operator algebras in mathematics and physics (Toronto, 2000)}, Fields Inst. Commun. \textbf{39}, Amer. Math. Soc., Providence, RI, 2003, 89--107; \eprint{math/0209333}.
				
				%\bibitem[JS93]{JS93} A.\,Joyal and R.\,Street, \textit{Braided tensor categories}, Adv. Math. \textbf{102} (1993), 20--78.
				
				\bibitem[KO02]{KO02} 
				A. Kirillov Jr. and V. Ostrik, On a $q$-analogue of the McKay correspondence and the ADE classification of $\mathfrak{sl}_2$ conformal field theories, Adv. Math. {\bf 171} (2002), 183--227.
				
				\bibitem[LL04]{LL04} 
				J. Lepowsky and H. Li, {\it Introduction to vertex operator algebras and their representations}, Progress in Mathematics, 227, Birkh\"auser Boston, Boston, MA, 2004.
				
				\bibitem[Li96]{Li96} H.\,Li, \textit{Local systems of vertex operators, vertex superalgebras and modules}, J. Pure Appl. Algebra \textbf{109} (1996), 143--195; \eprint{hep-th/9406185}.
				
				\bibitem[Li99]{Li99} 
				H. Li, Some finiteness properties of regular vertex operator algebras, J. Algebra {\bf 212} (1999), 495--514.
				
				\bibitem[MR10]{MR10}
				D. Manolopoulos and I. Runkel, A monoidal category for perturbed defects in conformal field theory, Comm. Math. Phys. {\bf 295} (2010), 327--362.
				
				\bibitem[McR22]{McR22} R.\,McRae,
				\textit{On semisimplicity of module categories for finite non-zero index vertex operator subalgebras},
				Lett. Math. Phys. \textbf{112} (2022), no.~2, Paper No.~25;
				\eprint{2103.07657v2}.
				
				\bibitem[MR24]{MR24} S.\,M\"oller and B.\,C.\,Rayhaun,
				Equivalence relations on vertex operator algebras, I: Genus,
				\href{https://arxiv.org/abs/2408.07117}{arXiv:2408.07117}.
				
				\bibitem[MS89]{MS89}
				G. Moore and N. Seiberg, \textit{Classical and quantum conformal field theory},
				Comm. Math. Phys. \textbf{123} (1989), no.~2, 177--254.
				
				\bibitem[Mu03a]{Mu03a} 
				M. M\"uger, From subfactors to categories and topology. II. The quantum double of tensor categories and subfactors, J. Pure Appl. Algebra {\bf 180} (2003), 159--219.
				
				\bibitem[Mu03b]{Mu03b}
				M. M\"uger, On the structure of modular categories, Proc. London Math. Soc. (3) {\bf 87} (2003), 291--308.
				
				%\bibitem[Ni80]{Ni80} V.\,V.\,Nikulin, \textit{Integral symmetric bilinear forms and some of their applications}, Izv. Akad. Nauk SSSR Ser. Mat. \textbf{43} (1979), 111--177; English transl., Math. USSR-Izv. \textbf{14} (1980), 103--167.
				
				\bibitem[ORS20]{ORS20} V.\,Ostrik, E.\,C.\,Rowell, and M.\,Sun,
				Symplectic level-rank duality via tensor categories,
				{\em J. Lie Theory} {\bf 30} (2020), 909--924.
				\href{https://arxiv.org/abs/2002.07744}{arXiv:2002.07744}.
				
				\bibitem[P07]{P07} O.\,Per\v{s}e,
				\textit{Vertex operator algebras associated to type $B$ affine Lie algebras on admissible half-integer levels},
				J. Algebra \textbf{307} (2007), no.~1, 215--248; \eprint{math/0512129}.
				
				\bibitem[RSW09]{RSW09} E.\,Rowell, R.\,Stong, and Z.\,Wang,
				On classification of modular tensor categories,
				{\em Comm. Math. Phys.} {\bf 292} (2009), 343--389.
				\href{https://arxiv.org/abs/0712.1377v4}{arXiv:0712.1377v4}.
				
				\bibitem[S06]{S06} S.\,F.\,Sawin,
				Closed subsets of the Weyl alcove and TQFTs,
				{\em Pacific J. Math.} {\bf 228} (2006), 305--324.
				\href{https://msp.org/pjm/2006/228-2/pjm-v228-n2-p06-p.pdf}{Publisher's PDF}.
				
				\bibitem[Wa93]{Wa93} W.\,Wang, \textit{Rationality of Virasoro vertex operator algebras}, Internat. Math. Res. Notices \textbf{1993}, no.~7, 197--211.
				
				\bibitem[X00]{X00} 
				F. Xu, Algebraic orbifold conformal field theories, in {\it Mathematical physics in mathematics and physics (Siena, 2000)}, 429--448, Fields Inst. Commun., 30, Amer. Math. Soc., Providence, RI.
				
				\bibitem[Z96]{Z96} 
				Y. Zhu, Modular invariance of characters of vertex operator algebras, J. Amer. Math. Soc. {\bf 9} (1996), 237--302.
				
			\end{thebibliography}
		\end{document}